\documentclass[11pt]{amsart}
\usepackage[a4paper,hmargin=27mm,vmargin=25mm]{geometry}
\usepackage{amsmath,amssymb,amsthm,mathtools}
\usepackage{booktabs,array,graphicx,xcolor,tikz}
\usepackage{placeins}
\usepackage{cite}
\usetikzlibrary{arrows.meta,calc,positioning,backgrounds}
\usepackage[hidelinks]{hyperref}
\hypersetup{
	pdftitle={A universal extension of the normalized Jacobi triple product tails},
	pdfauthor={Xiangyu Ding, Lisa Hui Sun, and Nian Hong Zhou}
}
\numberwithin{equation}{section}
\newtheorem{thm}{Theorem}[section]
\newtheorem{lem}[thm]{Lemma}

\newtheorem{cor}[thm]{Corollary}
\theoremstyle{remark}

\newcommand{\Nzero}{\mathbb Z_{\ge0}}
\newcommand{\Z}{\mathbb Z}
\newcommand{\Qcal}{\mathcal Q}
\newcommand{\Tcal}{\mathcal T}
\newcommand{\Pcal}{\mathcal P}
\newcommand{\Ncal}{\mathcal N}
\newcommand{\Hcal}{\mathcal H}

\DeclareMathOperator{\wt}{wt}

\allowdisplaybreaks
\definecolor{BulkA}{HTML}{D6EAF5}
\definecolor{BulkB}{HTML}{FBE5B5}
\definecolor{BulkC}{HTML}{EAD8EC}
\definecolor{BulkGray}{HTML}{E6E8EA}
\definecolor{BulkAStroke}{HTML}{17648C}
\definecolor{BulkBStroke}{HTML}{94620A}
\definecolor{BulkCStroke}{HTML}{7C3B7E}

\title[A universal extension of the normalized Jacobi triple product tails]{%
	A universal extension of the normalized\\ Jacobi triple product tails}
\author[X. Ding]{Xiangyu Ding}
\author[L. H. Sun]{Lisa Hui Sun}
\address[X. Ding and L. H. Sun]{Center for Combinatorics, LPMC, Nankai University, Tianjin 300071, P.R. China}
\email{dingmath@mail.nankai.edu.cn}
\email{sunhui@nankai.edu.cn}
\author[N. H. Zhou]{Nian Hong Zhou}
\address[N. H. Zhou]{School of Mathematics and Statistics, The Center for Applied Mathematics of Guangxi, Guangxi Normal University, Guilin 541006, Guangxi, P.R. China}
\email{nianhongzhou@gxnu.edu.cn}
\subjclass[2020]{05A17, 11P81, 33D15, 05A19}
\keywords{Jacobi triple product, truncated theta series, restricted partitions, positivity}
\date{}

\begin{document}
	\begin{abstract}
		For any integer  $k\ge2$, we prove that the formal power series
		\[
		F_k(x,y)=
		\frac{\sum_{j\ge0}(-1)^j
			x^{j(j+2k-1)/2}y^{j(j+2k+1)/2}\bigl(1-x^{2j+2k+1}\bigr)}
		{(1-x)(1-y)(1-x^2y)(1-xy^2)}
		\]
		has nonnegative coefficients.
		We first associate  each monomial
		$x^uy^{v-k}$ in the expansion of $(1-x^2y)(1-xy^2)F_k(x,y)$ with its exponent lattice point $(u,v)$.
		These points form a positive strip and a sequence of squares with
		alternating signs. We construct an injection from the negative
		points into the positive ones and show that each matched pair contributes
		a series with nonnegative coefficients to $F_k(x,y)$.
		By setting $x=z$ and $y=q/z$ for $k\ge2$ and pairing consecutive
		terms for $k=1$, we prove Zhou's conjecture on strict positivity
		for the finite Jacobi triple product tails. As corollaries, we derive inequalities
		for restricted partitions and ordered
		partition pairs.
	\end{abstract}
	\maketitle
	\enlargethispage{3pt}
	
	\section{Introduction}\label{sec:introduction}
	
	Euler's pentagonal number theorem  \cite{Andrews1998} 
	\begin{equation}\label{eq:euler}
		\prod_{j\ge1}(1-q^j)
		=1+\sum_{j\ge1}(-1)^j
		\Big(q^{j(3j-1)/2}+q^{j(3j+1)/2}\Big)
	\end{equation}
	leads to the classical recurrence for the partition function
	\[
	\sum_{j\in\Z}(-1)^j p\bigl(n-j(3j+1)/2\bigr)=0
	\qquad(n\ge1).
	\]
	Here $p(n)$ denotes the number of partitions of $n$, with $p(0)=1$
	and $p(n)=0$ for $n<0$. With the usual notation
	$(a;q)_n=\prod_{r=0}^{n-1}(1-aq^r)$ for $n\ge0$ and
	$(a;q)_\infty=\prod_{r\ge0}(1-aq^r)$, where an empty product is $1$,
	we have (see, for example, \cite{Andrews1998})
	\[
	\sum_{n\ge0}p(n)q^n=\frac1{(q;q)_\infty}.
	\]
	
	In 1951, Shanks \cite{Shanks1951} studied a finite form of
	\eqref{eq:euler}. Warnaar \cite{Warnaar2002} later obtained
	partial-sum analogues of the Rogers--Ramanujan identities, and
	Chapman \cite{Chapman2003} gave a combinatorial proof. In 2012,
	Andrews and Merca \cite{AndrewsMerca2012} established the truncated
	pentagonal number theorem
	\begin{equation*}
		\frac{\sum_{j=0}^{k-1}(-1)^j
			q^{j(3j+1)/2}(1-q^{2j+1})}{(q;q)_\infty}
		=1+(-1)^{k-1}\sum_{n\ge k}
		\frac{q^{\binom{k}{2}+(k+1)n}}
		{(1-q^n)(q;q)_{k-1}(q;q)_{n-k}}
	\end{equation*}
	for $k\ge1$. They interpreted the infinite sum on the right hand side
	combinatorially and obtained a family of linear inequalities for the
	partition function. Guo and Zeng \cite{GuoZeng2013} found analogous
	truncations of Gauss's identities. Andrews and Merca
	\cite{AndrewsMerca2018} and Xia, Yee, and Zhao \cite{XiaYeeZhao2022}
	gave unified truncated forms for these classical theta identities.
	
	Recall the compact notation $(a_1,a_2,\ldots,a_m;q)_n=\prod_{i=1}^m(a_i;q)_n$ for finite
	or infinite $n$. The Jacobi triple product identity reads
	\begin{equation}\label{eq:jacobi}
		\sum_{r\in\Z}(-1)^r q^{\binom r2}z^r
		=(z,q/z,q;q)_\infty,
	\end{equation}
	which provides a unified form for Euler's and Gauss's identities
	\cite[Appendix (II.28)]{GasperRahman2004}. For $j\ge0$, put
	\[
	T_j=\binom{j+1}{2},\qquad
	\chi_j(z)=\sum_{s=-j}^j z^s.
	\]
	Dividing both sides of \eqref{eq:jacobi} by $1-z$, we obtain
	\begin{align*}
		\sum_{j\ge0}(-1)^j q^{T_j}\chi_j(z)
		=(q;q)_\infty(zq,q/z;q)_\infty.
	\end{align*}
	
	Andrews and Merca \cite{AndrewsMerca2012} and, independently,
	Guo and Zeng \cite{GuoZeng2013} conjectured that the coefficient
	of $q^n$ in
	\begin{equation}\label{eq:classical-truncation}
		\frac{(-1)^{k-1}}{(q^S,q^{R-S},q^R;q^R)_\infty}
		\sum_{j=0}^{k-1}(-1)^j
		q^{RT_j-Sj}(1-q^{(2j+1)S})
	\end{equation}
	is nonnegative for $n\ge1$, $k\ge1$ and $1\le S<R/2$. Mao
	\cite{Mao2015} proved the conjecture analytically, and Yee
	\cite{Yee2015} gave a combinatorial proof.
	He, Ji, and Zang \cite{HeJiZang2016} gave a combinatorial proof of a related conjecture of Guo and Zeng  by using synchronized \(F\)-partitions. Wang and Yee
	\cite{WangYee2019} obtained an explicit expansion with nonnegative
	coefficients for  the series in \eqref{eq:classical-truncation}
	after subtracting its constant term $(-1)^{k-1}$.
	For related work on truncated theta series, see, for example,
	\cite{Merca2022,ChernWang2025,Xia2026,DingSun2025,SchlosserZhou2024}.
	
	Merca \cite[Conjecture 4.3]{Merca2021} further proposed
	a stronger conjecture concerning the series
	\begin{equation*}
		\Hcal_{R,S,k}(q)=
		\frac{\sum_{j\ge k}(-1)^{j-k}
			q^{RT_j-Sj}(1-q^{(2j+1)S})}
		{(q^S,q^{R-S};q^R)_\infty},
	\end{equation*}
	where $R>S\ge1$ and $k\ge1$.
	Merca conjectured that $\Hcal_{R,S,k}(q)\succeq0$, where
	$G\succeq0$ means that the coefficient of each term in the expansion of $G$ is nonnegative.
	More generally, $G\succeq H$ means that $G-H\succeq0$.
	Ballantine and Feigon \cite{BallantineFeigon2025} settled the
	cases $k=1,2,3$, and Ding and Sun proved the case $R=3S$ in \cite{DingSun2025}.
	Mao \cite{Mao2025} used the circle method to prove eventual
	nonnegativity for $\gcd(R,S)=1$. In \cite[Theorem 1.4]{DingSun2024}, Ding and Sun used restricted partitions
	and nonmodular infinite products to obtain explicit thresholds for
	nonnegativity when $1\le S\le R/2$.
	
	Notice that the series $\Hcal_{R,S,k}(q)$ is a specialization of the normalized Jacobi triple product
	tail 
	\begin{equation*}
		J_k(z,q)=
		\frac{\sum_{j\ge k}(-1)^{j-k}q^{T_j}\chi_j(z)}
		{(zq,q/z;q)_\infty}.
	\end{equation*}
	In \cite[Theorem 1.2]{DingSun2026}, Ding and Sun proved that
	\[
	[q^nz^s]J_k(z,q)\ge0
	\qquad(k\ge1,\ n\ge0,\ s\in\Z),
	\]
	where $[q^nz^s]A$ denotes the coefficient of $q^nz^s$ in $A$.
	Since
	\[
	\Hcal_{R,S,k}(q)=J_k(q^S,q^R),
	\]
	this fully confirmed Merca's conjecture.
	Zhou \cite{Zhou2026} subsequently used the classical $q$-series
	identities to establish the strict positivity throughout the support of
	$J_k(z,q)$.
	
	In this paper, we work with a formal power series in two independent
	variables $x$ and $y$. Let $\Nzero=\{0,1,2,\ldots\}$. 
	For $k\ge1$ and $j\in\Nzero$, set 
	\begin{equation*}
		e_j=\frac{j(j+2k-1)}2,\qquad
		f_j=\frac{j(j+2k+1)}2=e_j+j,
	\end{equation*}
	and define
	\begin{equation}\label{eq:F}
		F_k(x,y)=
		\frac{\sum_{j\ge0}(-1)^j
			x^{e_j}y^{f_j}(1-x^{2j+2k+1})}
		{(1-x)(1-y)(1-x^2y)(1-xy^2)}.
	\end{equation}
	We prove that the coefficients of $F_k(x,y)$ are nonnegative when $k\ge2$.
	
	\begin{thm}\label{thm:main}
		For every integer $k\ge2$,
		\begin{equation*}
			F_k(x,y)\in\Nzero[[x,y]].
		\end{equation*}
	\end{thm}
	The restriction $k\ge2$ is necessary since $[x^5y^4]F_1(x,y)=-1$.
	If we set $(x,y)=(q^S,q^{R-S})$, the denominator factors in
	\eqref{eq:F} correspond to the generating function of partitions with parts of sizes $S,R-S,R+S,2R-S$.
	Restricted partition functions with a fixed number of allowed part
	sizes have been used in \cite{DingSun2024,Zhou2024,Liu2025,LiuLiao2025} to study
	the positivity of truncated theta series. Liu and Liao
	\cite{LiuLiao2025}, for instance, treat the cases of four and five
	pairwise coprime sizes. The specialization of Theorem~\ref{thm:main}
	gives the nonnegativity of the coefficients without the coprimality assumptions.
	
	We can also use Theorem \ref{thm:main} for the finite bivariate Jacobi triple product tails.
	For integers $k,d\ge1$, Zhou \cite[Conjecture 4]{Zhou2024} considered
	\begin{equation*}
		J_k^{(d)}(z,q)=
		\frac{\sum_{j\ge k}(-1)^{j-k}q^{T_j}\chi_j(z)}
		{(zq,q/z;q)_d},
	\end{equation*}
	and conjectured that
	\[
	[q^{T_k+n}z^s]J_k^{(d)}(z,q)>0\qquad(-n-k\le s\le n+k)
	\]
	for $k\ge1$, $d\ge2$ and $n\ge0$.
	
	For $d\ge2$, we rewrite $J_k^{(d)}(z,q)$ as
	\begin{equation}\label{eq:Jd-J2}
		J_k^{(d)}(z,q)=
		\frac{J_k^{(2)}(z,q)}{(zq^3,q^3/z;q)_{d-2}},
	\end{equation}
	where the product on the right is infinite when $d=\infty$.
	Then it suffices to consider $d=2$ to prove the positivity assertion above.
	
	\begin{thm}\label{thm:Zhou}
		For every integer $k\ge1$ and all $n,s\in\Z$,
		\begin{equation*}
			[q^{T_k+n}z^s]J_k^{(2)}(z,q)
			\begin{cases}
				\ge1,&n\ge0,\quad |s|\le n+k,\\
				=0,&\text{otherwise}.
			\end{cases}
		\end{equation*}
	\end{thm}
	For $k\geq 2$, this result can be deduced as a corollary of Theorem \ref{thm:main}.
	When $k=1$, our approach is to pair consecutive terms in the
	numerator of $J_1^{(2)}(z,q)$ to obtain a lower bound for this series.
	Recently, Wu \cite[Theorem 1.1]{Wu2026} presented an argument for $J_k^{(2)}(z,q)$ by using Gaussian polynomial bounds,
	a combinatorial injection, and exact finite verification.
	
	In Section~\ref{sec:squares}, we first decompose the lattice points associated with the expansion of
	$(1-x^2y)(1-xy^2)F_k(x,y)$ into a strip and a sequence of lattice
	squares with alternating signs. We then reduce the proof of
	Theorem~\ref{thm:main} to the construction of an injection. In
	Section~\ref{sec:injection}, we match a subset of each negative square
	to the preceding positive square. In Section~\ref{subsec:remaining},
	we map the remaining points into the strip.
	In Section~\ref{sec:applications}, we prove Theorem~\ref{thm:Zhou}
	with the aid of Theorem~\ref{thm:main} for $k\ge2$ and
	Lemma~\ref{lem:odd-step} for $k=1$. Finally, two partition inequalities
	are derived in Section~\ref{sec:partitions}.
	
	\section{The decomposition of the exponent lattice points}\label{sec:squares}
	
	In this section, we represent the terms in the expansion of
	$(1-x^2y)(1-xy^2)F_k(x,y)$ by their exponent lattice points.
	We then decompose these points into a positive strip and a sequence
	of lattice squares with alternating signs.
	
	For $n\in\Nzero$, we write
	\[
	[n]_z=\sum_{r=0}^{n-1}z^r,\qquad [0]_z=0.
	\]
	Obviously, when $z=q$, this is just the $q$-analogue of the nonnegative integer $n$.
	We first write $F_k(x,y)$ as follows.
	
	\begin{lem}\label{lem:squares}
		For $k\ge1$,
		\begin{equation}\label{eq:squares}
			(1-x^2y)(1-xy^2)F_k(x,y)
			=\frac{[k]_x}{1-y}
			+\sum_{m\ge1}(-1)^{m-1}
			x^{e_m}y^{e_m-k}[m+k]_x[m+k]_y.
		\end{equation}
	\end{lem}
	
	\begin{proof}
		Let $G_k(x,y)=(1-x^2y)(1-xy^2)F_k(x,y)$. By \eqref{eq:F}, we obtain
		\begin{equation}\label{eq-gkxy}
			G_k(x,y)=\frac{1}{1-y}\sum_{j\ge0}(-1)^j
			x^{e_j}y^{f_j}[2j+2k+1]_x.
		\end{equation}
		Applying $[a+b]_x=[a]_x+x^a[b]_x$, we find that
		\[
		[2j+2k+1]_x=[j+k]_x+x^{j+k}[j+k+1]_x.
		\]
		Substituting this identity into \eqref{eq-gkxy} and noting
		that $e_{j+1}-e_j=j+k$, we obtain
		\begin{align*}
			G_k(x,y)&=
			\frac{1}{1-y}\sum_{j\ge0}(-1)^j
			x^{e_j}y^{f_j}[j+k]_x+
			\frac{1}{1-y}\sum_{j\ge0}(-1)^j
			x^{e_{j+1}}y^{f_j}[j+k+1]_x.
		\end{align*}
		The $j=0$ term in the first sum contributes $[k]_x/(1-y)$.
		In the second sum, we set $m=j+1$. Thus
		\begin{align*}
			G_k(x,y)&=\frac{[k]_x}{1-y}
			+\frac{1}{1-y}\sum_{m\ge1}(-1)^m x^{e_m}y^{f_m}[m+k]_x+\frac{1}{1-y}\sum_{m\ge1}(-1)^{m-1}
			x^{e_m}y^{f_{m-1}}[m+k]_x\\
			&=\frac{[k]_x}{1-y}
			+\sum_{m\ge1}(-1)^{m-1}x^{e_m}[m+k]_x
			\frac{y^{f_{m-1}}-y^{f_m}}{1-y}.
		\end{align*}
		Since
		\[
		f_{m-1}=\frac{(m-1)(m+2k)}2=e_m-k,
		\qquad f_m-f_{m-1}=m+k,
		\]
		we have
		\[
		\frac{y^{f_{m-1}}-y^{f_m}}{1-y}
		=y^{e_m-k}\frac{1-y^{m+k}}{1-y}
		=y^{e_m-k}[m+k]_y,
		\]
		which gives \eqref{eq:squares}.
	\end{proof}
	
	In the remainder of this section and in Sections~\ref{sec:injection}
	and~\ref{subsec:remaining}, we assume that $k\ge2$. To represent the terms
	in \eqref{eq:squares} by lattice points, we assign to $p=(u,v)$,
	where $u\ge0$ and $v\ge k$, the weight
	\[
	\wt(p)=x^uy^{v-k}.
	\]
	On the right-hand side of \eqref{eq:squares}, the lattice
	points corresponding to the monomials $x^uy^{v-k}$ in the first term
	form the strip
	\[
	\Tcal=\{(u,v)\in\Z^2:0\le u<k,\ v\ge k\}.
	\]
	Since $e_{m+1}-e_m=m+k$, the exponent lattice points in
	the summand indexed by $m\ge1$ form the square
	\[
	\Qcal_m=\{(u,v)\in\Z^2:e_m\le u,v<e_{m+1}\}.
	\]
	The strip $\Tcal$ and the squares $\Qcal_m$ with odd $m$
	contribute positive terms, whereas the squares with even $m$ contribute
	negative terms. We separate the points according to their signs and write
	\[
	\Pcal=\Tcal\sqcup\Bigl(\bigsqcup_{\substack{m\ge1\\m\text{ odd}}}\Qcal_m\Bigr),
	\qquad
	\Ncal=\bigsqcup_{\substack{m\ge2\\m\text{ even}}}\Qcal_m.
	\]
	Here $\sqcup$ denotes disjoint union. With this notation, we can express
	Lemma~\ref{lem:squares} as a weighted sum over the two sets.
	\begin{equation}\label{eq:signed-points}
		F_k(x,y)=\frac{
			\displaystyle\sum_{p\in\Pcal}\wt(p)
			-\displaystyle\sum_{p\in\Ncal}\wt(p)}
		{(1-x^2y)(1-xy^2)}.
	\end{equation}
	Each exponent pair in the expansion of $(1-x^2y)^{-1}(1-xy^2)^{-1}$
	is a nonnegative integer combination of $(2,1)$ and $(1,2)$.
	We use the coordinates
	\begin{equation*}
		U(u,v)=2u-v,\qquad V(u,v)=2v-u.
	\end{equation*}
	These coordinates send $(2,1)$ to $(3,0)$ and $(1,2)$ to $(0,3)$. For integer points $p,p'$, the conditions
	\begin{equation}\label{eq:matching-order}
		U(p')\le U(p),\qquad V(p')\le V(p),\qquad
		V(p')\equiv V(p)\pmod3
	\end{equation}
	are equivalent to
	\begin{equation}\label{eq:displacement}
		p-p'=\alpha(2,1)+\beta(1,2),\qquad
		\alpha=\frac{U(p)-U(p')}3\in\Nzero,
		\quad\beta=\frac{V(p)-V(p')}3\in\Nzero.
	\end{equation}
	Because $U(u,v)-V(u,v)=3(u-v)$, the congruence on $V$ also gives the divisibility by $3$ needed for $\alpha$.
	
	Write $X=x^2y$ and $Y=xy^2$. Under \eqref{eq:displacement}, the weight of $p$ is $\wt(p)=\wt(p')X^\alpha Y^\beta$, so each matched pair contributes
	\begin{equation}\label{eq:paired-positive}
		\frac{\wt(p')-\wt(p)}{(1-X)(1-Y)}
		=\wt(p')\left(
		\frac{[\alpha]_X}{1-Y}
		+\frac{X^\alpha[\beta]_Y}{1-X}\right)\succeq0.
	\end{equation}
	To prove Theorem~\ref{thm:main}, it therefore suffices to
	assign to each $p\in\Ncal$ a distinct point $p'\in\Pcal$ satisfying
	\eqref{eq:matching-order}. Indeed, each pair contributes the nonnegative
	series in \eqref{eq:paired-positive}, and every unpaired point $p'\in\Pcal$
	contributes $\wt(p')/((1-X)(1-Y))$. 
	
	We construct the injection
	\begin{align*}
		\phi\colon\ &\Ncal\longrightarrow\Pcal\\
		&p\longmapsto p'
	\end{align*}
	in two stages. For each even $m\ge2$, the negative square $\Qcal_m$ in $\Ncal$
	has $m+k$ points in each row, one more than the preceding positive
	square $\Qcal_{m-1}$. In Section~\ref{sec:injection}, we select
	$(m+k-1)^2$ points of $\Qcal_m$ and map them bijectively onto
	$\Qcal_{m-1}$. This leaves $2(m+k)-1$ points in $\Qcal_m$.
	In Section~\ref{subsec:remaining}, we further map these remaining points into the first
	two columns of $\Tcal$ by using disjoint subsets of the strip for
	different values of $m$.
	
	\section{Injection between two consecutive squares}\label{sec:injection}
	In this section, we consider the first stage of the injection $\phi$ by mapping a subset of the square $ \Qcal_m$ with negative sign to $\Qcal_{m-1} $ with positive sign.
	
	Fix an even integer $m\ge2$ and put
	\[
	t=e_m,\qquad a=m+k-1\ge3.
	\]
	Since $e_{m-1}=t-a$ and $e_{m+1}=t+a+1$, we have
	\[
	\Qcal_m=\{t,t+1,\ldots,t+a\}^2,\qquad
	\Qcal_{m-1}=\{t-a,t-a+1,\ldots,t-1\}^2.
	\]
	We translate each point in both \(\mathcal Q_m\) and \(\mathcal Q_{m-1}\) by $t$ units to the left and $t$ units downward, so that their lower-left corners are now \((0,0)\) and \((-a,-a)\), respectively.
	This translation leaves $p-p'$ unchanged. We may therefore describe
	the matching independently of $t$. 
	
	Write $i$ for the column and $j$
	for the row of a point in the translated square $\Qcal_m-(t,t)$,
	and number the rows from the bottom to the top.
	We shall choose a subset $D_a$ consisting of \(a^2\) of the \((a+1)^2\) points in $\{0,1,\ldots,a\}^2$ and define $\phi$ on $D_a+(t,t)\subset\Qcal_m\subset\Ncal$ so that
	$\phi(D_a+(t,t))=\Qcal_{m-1}$
	and each pair $p,\phi(p)$ satisfies \eqref{eq:displacement}.
	
	\medskip\noindent\textbf{Step 1. Choose the subsets of $\Qcal_m$.}
	Omitting the leftmost column and the top row of $\Qcal_m-(t,t)$, we obtain
	\[
	D_a^0=\{(i,j)\in\Z^2:1\le i\le a,\ 0\le j<a\},\qquad D_a^0+(t,t)\subset\Qcal_m.
	\]
	Thus we take
	\[
	D_a=
	\begin{cases}
		D_a^0,&a\equiv0,1\pmod3,\\
		\bigl(D_a^0\setminus\{(a-1,a-1)\}\bigr)\cup\{(a-1,a)\},
		&a\equiv2\pmod3.
	\end{cases}
	\]
	
	\medskip\noindent\textbf{Step 2. Match the selected points.}
	We define a bijection
	\[
	\psi_a\colon D_a\longrightarrow\{0,1,\ldots,a-1\}^2
	\]
	by $\psi_a(i,j)=(i',j')$, where $i'$ and $j'$ count columns
	and rows from the lower left corner of $\Qcal_{m-1}$, starting at $0$.
	In the original coordinates, we set
	\begin{equation}\label{eq:local-map}
		\phi(t+i,t+j)=(t-a,t-a)+\psi_a(i,j)
		\qquad\bigl((i,j)\in D_a\bigr).
	\end{equation}
	
	For $a\equiv1\pmod3$, we simply shift each column one unit to the left.
	\begin{equation}\label{eq:psi1}
		\psi_a(i,j)=(i-1,j).
	\end{equation}
	The inverse sends $(i',j')$ to $(i'+1,j')$.
	
	For $a\equiv0\pmod3$, we permute the rows cyclically and set
	\begin{equation}\label{eq:psi0}
		\psi_a(i,j)=\bigl(i-1,(j+1)\bmod a\bigr).
	\end{equation}
	Here $A\bmod a$ is the least nonnegative residue of $A$ modulo $a$.
	Thus row $a-1$ goes to row $0$ and all other rows move up
	one unit. Reversing the two shifts gives the inverse
	\[
	\psi_a^{-1}(i',j')=
	\bigl(i'+1,(j'-1)\bmod a\bigr).
	\]
	Figure~\ref{fig:three-maps} illustrates these two
	rules. In both figures, equal labels indicate matched points and
	gray circles denote points left for Section~\ref{subsec:remaining}.
	
	\tikzset{
		bulkCell/.style={circle,minimum size=.22cm,
			inner sep=0pt,font=\sffamily\scriptsize,text=black,line width=.35pt},
		bulkA/.style={bulkCell,fill=BulkA,draw=BulkAStroke},
		bulkB/.style={bulkCell,fill=BulkB,draw=BulkBStroke},
		bulkC/.style={bulkCell,fill=BulkC,draw=BulkCStroke,line width=.55pt},
		bulkInactive/.style={circle,minimum size=.14cm,inner sep=0pt,fill=BulkGray,draw=black!30,line width=.35pt},
		bulkRemoved/.style={bulkCell,fill=BulkGray,draw=black!70,dash pattern=on .8pt off .65pt,line width=.5pt,text=black!70},
		bulkAdded/.style={bulkC,double=white,double distance=.8pt,line width=.40pt},
		bulkCyclePoint/.style={circle,minimum size=.20cm,inner sep=0pt,line width=.45pt},
		bulkLabel/.style={font=\sffamily\scriptsize,text=black,inner sep=0pt,anchor=south west},
		bulkCycleLabel/.style={font=\normalsize,text=black,inner sep=0pt,anchor=south},
		bulkCycleArrow/.style={-{Stealth[length=1.8mm]},line width=.55pt},
		bulkAxis/.style={-{Stealth[length=1.8mm]},line width=.35pt},
		bulkTick/.style={font=\scriptsize,inner sep=1pt},
		bulkMapArrow/.style={-{Stealth[length=2.2mm]},line width=.65pt}
	}
	
	\newcommand{\BulkCycle}[4]{%
		\node[bulkCyclePoint,draw=#1,fill=#2] (cy0) at (0,0) {};
		\node[bulkCyclePoint,draw=#1,fill=#2] (cy1) at (1.4,0) {};
		\node[bulkCyclePoint,draw=#1,fill=#2] (cy2) at (2.8,0) {};
		\node[bulkCycleLabel] at (0,.20) {$0$};
		\node[bulkCycleLabel] at (1.4,.20) {$#3$};
		\node[bulkCycleLabel] at (2.8,.20) {$#4$};
		\draw[bulkCycleArrow,#1] (cy0.east)--(cy1.west);
		\draw[bulkCycleArrow,#1] (cy1.east)--(cy2.west);
		\draw[bulkCycleArrow,#1] (cy2.south) to[out=-90,in=-90,looseness=.8] (cy0.south);
	}
	
	\newcommand{\BulkMapsOverview}[1][.98\linewidth]{%
		\resizebox{#1}{!}{%
			\begin{tikzpicture}[x=1cm,y=1cm,
				bulkLabel/.append style={font=\sffamily\normalsize},
				bulkTick/.append style={font=\normalsize}]
				\begin{scope}[shift={(0,0)}]
					\begin{scope}[shift={(0,0)}]
						\draw[step=1cm,black!13,line width=.25pt] (0,0) grid (3,3);
						\node[bulkInactive] at (0,0) {};
						\node[bulkA] at (1,0) {};
						\node[bulkLabel] at (1.14,0.13) {A1};
						\node[bulkA] at (2,0) {};
						\node[bulkLabel] at (2.14,0.13) {A2};
						\node[bulkA] at (3,0) {};
						\node[bulkLabel] at (3.14,0.13) {A3};
						\node[bulkInactive] at (0,1) {};
						\node[bulkA] at (1,1) {};
						\node[bulkLabel] at (1.14,1.13) {A4};
						\node[bulkA] at (2,1) {};
						\node[bulkLabel] at (2.14,1.13) {A5};
						\node[bulkA] at (3,1) {};
						\node[bulkLabel] at (3.14,1.13) {A6};
						\node[bulkInactive] at (0,2) {};
						\node[bulkB] at (1,2) {};
						\node[bulkLabel] at (1.14,2.13) {B1};
						\node[bulkB] at (2,2) {};
						\node[bulkLabel] at (2.14,2.13) {B2};
						\node[bulkB] at (3,2) {};
						\node[bulkLabel] at (3.14,2.13) {B3};
						\node[bulkInactive] at (0,3) {};
						\node[bulkInactive] at (1,3) {};
						\node[bulkInactive] at (2,3) {};
						\node[bulkInactive] at (3,3) {};
						\draw[bulkAxis] (-.76,-.76)--(3.85,-.76) node[right] {$i$};
						\draw[bulkAxis] (-.76,-.76)--(-.76,3.85) node[above] {$j$};
						\draw[line width=.25pt] (0,-.76)--(0,-.87) node[below,bulkTick] {0};
						\draw[line width=.25pt] (-.76,0)--(-.87,0) node[left,bulkTick] {0};
						\draw[line width=.25pt] (1,-.76)--(1,-.87) node[below,bulkTick] {1};
						\draw[line width=.25pt] (-.76,1)--(-.87,1) node[left,bulkTick] {1};
						\draw[line width=.25pt] (2,-.76)--(2,-.87) node[below,bulkTick] {2};
						\draw[line width=.25pt] (-.76,2)--(-.87,2) node[left,bulkTick] {2};
						\draw[line width=.25pt] (3,-.76)--(3,-.87) node[below,bulkTick] {3};
						\draw[line width=.25pt] (-.76,3)--(-.87,3) node[left,bulkTick] {3};
						\node[font=\large] at (1.5,4.02) {Source $(i,j)$};
					\end{scope}
					\begin{scope}[shift={(6.15,0)}]
						\draw[step=1cm,black!13,line width=.25pt] (0,0) grid (2,2);
						\node[bulkB] at (0,0) {};
						\node[bulkLabel] at (0.14,0.13) {B1};
						\node[bulkB] at (1,0) {};
						\node[bulkLabel] at (1.14,0.13) {B2};
						\node[bulkB] at (2,0) {};
						\node[bulkLabel] at (2.14,0.13) {B3};
						\node[bulkA] at (0,1) {};
						\node[bulkLabel] at (0.14,1.13) {A1};
						\node[bulkA] at (1,1) {};
						\node[bulkLabel] at (1.14,1.13) {A2};
						\node[bulkA] at (2,1) {};
						\node[bulkLabel] at (2.14,1.13) {A3};
						\node[bulkA] at (0,2) {};
						\node[bulkLabel] at (0.14,2.13) {A4};
						\node[bulkA] at (1,2) {};
						\node[bulkLabel] at (1.14,2.13) {A5};
						\node[bulkA] at (2,2) {};
						\node[bulkLabel] at (2.14,2.13) {A6};
						\draw[bulkAxis] (-.76,-.76)--(2.85,-.76) node[right] {$i'$};
						\draw[bulkAxis] (-.76,-.76)--(-.76,2.85) node[above] {$j'$};
						\draw[line width=.25pt] (0,-.76)--(0,-.87) node[below,bulkTick] {0};
						\draw[line width=.25pt] (-.76,0)--(-.87,0) node[left,bulkTick] {0};
						\draw[line width=.25pt] (1,-.76)--(1,-.87) node[below,bulkTick] {1};
						\draw[line width=.25pt] (-.76,1)--(-.87,1) node[left,bulkTick] {1};
						\draw[line width=.25pt] (2,-.76)--(2,-.87) node[below,bulkTick] {2};
						\draw[line width=.25pt] (-.76,2)--(-.87,2) node[left,bulkTick] {2};
						\node[font=\large] at (1.0,4.02) {Target $(i',j')$};
					\end{scope}
					\draw[bulkMapArrow] (3.7,1.0)--(4.85,1.0) node[midway,above,font=\large] {$\psi_3$};
					\node[font=\large] at (4.075,4.9) {$a=3\quad(a\equiv0\pmod3)$};
					\node[font=\large] at (4.075,-1.83) {$(i',j')=(i-1,(j+1)\bmod 3)$};
					\node[font=\large,anchor=east] at (2.3,-2.75) {Rows:};
					\begin{scope}[shift={(2.8,-2.75)}]
						\BulkCycle{BulkAStroke}{BulkA}{1}{2}
					\end{scope}
				\end{scope}
				\begin{scope}[shift={(12.4,0)}]
					\begin{scope}[shift={(0,0)}]
						\draw[step=1cm,black!13,line width=.25pt] (0,0) grid (4,4);
						\node[bulkInactive] at (0,0) {};
						\node[bulkA] at (1,0) {};
						\node[bulkLabel] at (1.14,0.13) {A1};
						\node[bulkA] at (2,0) {};
						\node[bulkLabel] at (2.14,0.13) {A2};
						\node[bulkA] at (3,0) {};
						\node[bulkLabel] at (3.14,0.13) {A3};
						\node[bulkA] at (4,0) {};
						\node[bulkLabel] at (4.14,0.13) {A4};
						\node[bulkInactive] at (0,1) {};
						\node[bulkA] at (1,1) {};
						\node[bulkLabel] at (1.14,1.13) {A5};
						\node[bulkA] at (2,1) {};
						\node[bulkLabel] at (2.14,1.13) {A6};
						\node[bulkA] at (3,1) {};
						\node[bulkLabel] at (3.14,1.13) {A7};
						\node[bulkA] at (4,1) {};
						\node[bulkLabel] at (4.14,1.13) {A8};
						\node[bulkInactive] at (0,2) {};
						\node[bulkA] at (1,2) {};
						\node[bulkLabel] at (1.14,2.13) {A9};
						\node[bulkA] at (2,2) {};
						\node[bulkLabel] at (2.14,2.13) {A10};
						\node[bulkA] at (3,2) {};
						\node[bulkLabel] at (3.14,2.13) {A11};
						\node[bulkA] at (4,2) {};
						\node[bulkLabel] at (4.14,2.13) {A12};
						\node[bulkInactive] at (0,3) {};
						\node[bulkA] at (1,3) {};
						\node[bulkLabel] at (1.14,3.13) {A13};
						\node[bulkA] at (2,3) {};
						\node[bulkLabel] at (2.14,3.13) {A14};
						\node[bulkA] at (3,3) {};
						\node[bulkLabel] at (3.14,3.13) {A15};
						\node[bulkA] at (4,3) {};
						\node[bulkLabel] at (4.14,3.13) {A16};
						\node[bulkInactive] at (0,4) {};
						\node[bulkInactive] at (1,4) {};
						\node[bulkInactive] at (2,4) {};
						\node[bulkInactive] at (3,4) {};
						\node[bulkInactive] at (4,4) {};
						\draw[bulkAxis] (-.76,-.76)--(4.85,-.76) node[right] {$i$};
						\draw[bulkAxis] (-.76,-.76)--(-.76,4.85) node[above] {$j$};
						\draw[line width=.25pt] (0,-.76)--(0,-.87) node[below,bulkTick] {0};
						\draw[line width=.25pt] (-.76,0)--(-.87,0) node[left,bulkTick] {0};
						\draw[line width=.25pt] (1,-.76)--(1,-.87) node[below,bulkTick] {1};
						\draw[line width=.25pt] (-.76,1)--(-.87,1) node[left,bulkTick] {1};
						\draw[line width=.25pt] (2,-.76)--(2,-.87) node[below,bulkTick] {2};
						\draw[line width=.25pt] (-.76,2)--(-.87,2) node[left,bulkTick] {2};
						\draw[line width=.25pt] (3,-.76)--(3,-.87) node[below,bulkTick] {3};
						\draw[line width=.25pt] (-.76,3)--(-.87,3) node[left,bulkTick] {3};
						\draw[line width=.25pt] (4,-.76)--(4,-.87) node[below,bulkTick] {4};
						\draw[line width=.25pt] (-.76,4)--(-.87,4) node[left,bulkTick] {4};
						\node[font=\large] at (2.0,5.02) {Source $(i,j)$};
					\end{scope}
					\begin{scope}[shift={(7.15,0)}]
						\draw[step=1cm,black!13,line width=.25pt] (0,0) grid (3,3);
						\node[bulkA] at (0,0) {};
						\node[bulkLabel] at (0.14,0.13) {A1};
						\node[bulkA] at (1,0) {};
						\node[bulkLabel] at (1.14,0.13) {A2};
						\node[bulkA] at (2,0) {};
						\node[bulkLabel] at (2.14,0.13) {A3};
						\node[bulkA] at (3,0) {};
						\node[bulkLabel] at (3.14,0.13) {A4};
						\node[bulkA] at (0,1) {};
						\node[bulkLabel] at (0.14,1.13) {A5};
						\node[bulkA] at (1,1) {};
						\node[bulkLabel] at (1.14,1.13) {A6};
						\node[bulkA] at (2,1) {};
						\node[bulkLabel] at (2.14,1.13) {A7};
						\node[bulkA] at (3,1) {};
						\node[bulkLabel] at (3.14,1.13) {A8};
						\node[bulkA] at (0,2) {};
						\node[bulkLabel] at (0.14,2.13) {A9};
						\node[bulkA] at (1,2) {};
						\node[bulkLabel] at (1.14,2.13) {A10};
						\node[bulkA] at (2,2) {};
						\node[bulkLabel] at (2.14,2.13) {A11};
						\node[bulkA] at (3,2) {};
						\node[bulkLabel] at (3.14,2.13) {A12};
						\node[bulkA] at (0,3) {};
						\node[bulkLabel] at (0.14,3.13) {A13};
						\node[bulkA] at (1,3) {};
						\node[bulkLabel] at (1.14,3.13) {A14};
						\node[bulkA] at (2,3) {};
						\node[bulkLabel] at (2.14,3.13) {A15};
						\node[bulkA] at (3,3) {};
						\node[bulkLabel] at (3.14,3.13) {A16};
						\draw[bulkAxis] (-.76,-.76)--(3.85,-.76) node[right] {$i'$};
						\draw[bulkAxis] (-.76,-.76)--(-.76,3.85) node[above] {$j'$};
						\draw[line width=.25pt] (0,-.76)--(0,-.87) node[below,bulkTick] {0};
						\draw[line width=.25pt] (-.76,0)--(-.87,0) node[left,bulkTick] {0};
						\draw[line width=.25pt] (1,-.76)--(1,-.87) node[below,bulkTick] {1};
						\draw[line width=.25pt] (-.76,1)--(-.87,1) node[left,bulkTick] {1};
						\draw[line width=.25pt] (2,-.76)--(2,-.87) node[below,bulkTick] {2};
						\draw[line width=.25pt] (-.76,2)--(-.87,2) node[left,bulkTick] {2};
						\draw[line width=.25pt] (3,-.76)--(3,-.87) node[below,bulkTick] {3};
						\draw[line width=.25pt] (-.76,3)--(-.87,3) node[left,bulkTick] {3};
						\node[font=\large] at (1.5,5.02) {Target $(i',j')$};
					\end{scope}
					\draw[bulkMapArrow] (4.7,1.5)--(5.85,1.5) node[midway,above,font=\large] {$\psi_4$};
					\node[font=\large] at (5.075,5.9) {$a=4\quad(a\equiv1\pmod3)$};
					\node[font=\large] at (5.075,-1.83) {$(i',j')=(i-1,j)$};
					\node[font=\large] at (5.075,-2.75) {Rows: $j\mapsto j$};
				\end{scope}
	\end{tikzpicture}}}
	
	\newcommand{\BulkMapFiveDetail}[1][.60\linewidth]{%
		\resizebox{#1}{!}{%
			\begin{tikzpicture}[x=1cm,y=1cm,
				bulkLabel/.append style={font=\sffamily\normalsize},
				bulkTick/.append style={font=\small}]
				\begin{scope}[shift={(0,0)}]
					\draw[step=1cm,black!13,line width=.25pt] (0,0) grid (5,5);
					\node[bulkInactive] at (0,0) {};
					\node[bulkA] at (1,0) {};
					\node[bulkLabel] at (1.14,0.13) {A1};
					\node[bulkA] at (2,0) {};
					\node[bulkLabel] at (2.14,0.13) {A2};
					\node[bulkA] at (3,0) {};
					\node[bulkLabel] at (3.14,0.13) {A3};
					\node[bulkA] at (4,0) {};
					\node[bulkLabel] at (4.14,0.13) {A4};
					\node[bulkA] at (5,0) {};
					\node[bulkLabel] at (5.14,0.13) {A5};
					\node[bulkInactive] at (0,1) {};
					\node[bulkA] at (1,1) {};
					\node[bulkLabel] at (1.14,1.13) {A6};
					\node[bulkA] at (2,1) {};
					\node[bulkLabel] at (2.14,1.13) {A7};
					\node[bulkA] at (3,1) {};
					\node[bulkLabel] at (3.14,1.13) {A8};
					\node[bulkA] at (4,1) {};
					\node[bulkLabel] at (4.14,1.13) {A9};
					\node[bulkA] at (5,1) {};
					\node[bulkLabel] at (5.14,1.13) {A10};
					\node[bulkInactive] at (0,2) {};
					\node[bulkA] at (1,2) {};
					\node[bulkLabel] at (1.14,2.13) {A11};
					\node[bulkA] at (2,2) {};
					\node[bulkLabel] at (2.14,2.13) {A12};
					\node[bulkA] at (3,2) {};
					\node[bulkLabel] at (3.14,2.13) {A13};
					\node[bulkA] at (4,2) {};
					\node[bulkLabel] at (4.14,2.13) {A14};
					\node[bulkA] at (5,2) {};
					\node[bulkLabel] at (5.14,2.13) {A15};
					\node[bulkInactive] at (0,3) {};
					\node[bulkB] at (1,3) {};
					\node[bulkLabel] at (1.14,3.13) {B1};
					\node[bulkB] at (2,3) {};
					\node[bulkLabel] at (2.14,3.13) {B2};
					\node[bulkB] at (3,3) {};
					\node[bulkLabel] at (3.14,3.13) {B3};
					\node[bulkC] at (4,3) {};
					\node[bulkLabel] at (4.14,3.13) {C1};
					\node[bulkC] at (5,3) {};
					\node[bulkLabel] at (5.14,3.13) {C2};
					\node[bulkInactive] at (0,4) {};
					\node[bulkB] at (1,4) {};
					\node[bulkLabel] at (1.14,4.13) {B4};
					\node[bulkB] at (2,4) {};
					\node[bulkLabel] at (2.14,4.13) {B5};
					\node[bulkB] at (3,4) {};
					\node[bulkLabel] at (3.14,4.13) {B6};
					\node[bulkRemoved] at (4,4) {};
					\node[bulkLabel] at (4.14,4.13) {$\times$};
					\node[bulkC] at (5,4) {};
					\node[bulkLabel] at (5.14,4.13) {C3};
					\node[bulkInactive] at (0,5) {};
					\node[bulkInactive] at (1,5) {};
					\node[bulkInactive] at (2,5) {};
					\node[bulkInactive] at (3,5) {};
					\node[bulkAdded] at (4,5) {};
					\node[bulkLabel] at (4.14,5.13) {C4};
					\node[bulkInactive] at (5,5) {};
					\draw[bulkAxis] (-.76,-.76)--(5.85,-.76) node[right] {$i$};
					\draw[bulkAxis] (-.76,-.76)--(-.76,5.85) node[above] {$j$};
					\draw[line width=.25pt] (0,-.76)--(0,-.87) node[below,bulkTick] {0};
					\draw[line width=.25pt] (-.76,0)--(-.87,0) node[left,bulkTick] {0};
					\draw[line width=.25pt] (1,-.76)--(1,-.87) node[below,bulkTick] {1};
					\draw[line width=.25pt] (-.76,1)--(-.87,1) node[left,bulkTick] {1};
					\draw[line width=.25pt] (2,-.76)--(2,-.87) node[below,bulkTick] {2};
					\draw[line width=.25pt] (-.76,2)--(-.87,2) node[left,bulkTick] {2};
					\draw[line width=.25pt] (3,-.76)--(3,-.87) node[below,bulkTick] {3};
					\draw[line width=.25pt] (-.76,3)--(-.87,3) node[left,bulkTick] {3};
					\draw[line width=.25pt] (4,-.76)--(4,-.87) node[below,bulkTick] {4};
					\draw[line width=.25pt] (-.76,4)--(-.87,4) node[left,bulkTick] {4};
					\draw[line width=.25pt] (5,-.76)--(5,-.87) node[below,bulkTick] {5};
					\draw[line width=.25pt] (-.76,5)--(-.87,5) node[left,bulkTick] {5};
					\node[font=\small] at (2.5,6.02) {Source $(i,j)$};
				\end{scope}
				\begin{scope}[shift={(8.15,0)}]
					\draw[step=1cm,black!13,line width=.25pt] (0,0) grid (4,4);
					\node[bulkA] at (0,0) {};
					\node[bulkLabel] at (0.14,0.13) {A6};
					\node[bulkA] at (1,0) {};
					\node[bulkLabel] at (1.14,0.13) {A7};
					\node[bulkA] at (2,0) {};
					\node[bulkLabel] at (2.14,0.13) {A8};
					\node[bulkA] at (3,0) {};
					\node[bulkLabel] at (3.14,0.13) {A9};
					\node[bulkA] at (4,0) {};
					\node[bulkLabel] at (4.14,0.13) {A10};
					\node[bulkA] at (0,1) {};
					\node[bulkLabel] at (0.14,1.13) {A11};
					\node[bulkA] at (1,1) {};
					\node[bulkLabel] at (1.14,1.13) {A12};
					\node[bulkA] at (2,1) {};
					\node[bulkLabel] at (2.14,1.13) {A13};
					\node[bulkA] at (3,1) {};
					\node[bulkLabel] at (3.14,1.13) {A14};
					\node[bulkA] at (4,1) {};
					\node[bulkLabel] at (4.14,1.13) {A15};
					\node[bulkA] at (0,2) {};
					\node[bulkLabel] at (0.14,2.13) {A1};
					\node[bulkA] at (1,2) {};
					\node[bulkLabel] at (1.14,2.13) {A2};
					\node[bulkA] at (2,2) {};
					\node[bulkLabel] at (2.14,2.13) {A3};
					\node[bulkA] at (3,2) {};
					\node[bulkLabel] at (3.14,2.13) {A4};
					\node[bulkA] at (4,2) {};
					\node[bulkLabel] at (4.14,2.13) {A5};
					\node[bulkB] at (0,3) {};
					\node[bulkLabel] at (0.14,3.13) {B2};
					\node[bulkB] at (1,3) {};
					\node[bulkLabel] at (1.14,3.13) {B3};
					\node[bulkB] at (2,3) {};
					\node[bulkLabel] at (2.14,3.13) {B1};
					\node[bulkC] at (3,3) {};
					\node[bulkLabel] at (3.14,3.13) {C2};
					\node[bulkC] at (4,3) {};
					\node[bulkLabel] at (4.14,3.13) {C3};
					\node[bulkB] at (0,4) {};
					\node[bulkLabel] at (0.14,4.13) {B5};
					\node[bulkB] at (1,4) {};
					\node[bulkLabel] at (1.14,4.13) {B6};
					\node[bulkB] at (2,4) {};
					\node[bulkLabel] at (2.14,4.13) {B4};
					\node[bulkC] at (3,4) {};
					\node[bulkLabel] at (3.14,4.13) {C4};
					\node[bulkC] at (4,4) {};
					\node[bulkLabel] at (4.14,4.13) {C1};
					\draw[bulkAxis] (-.76,-.76)--(4.85,-.76) node[right] {$i'$};
					\draw[bulkAxis] (-.76,-.76)--(-.76,4.85) node[above] {$j'$};
					\draw[line width=.25pt] (0,-.76)--(0,-.87) node[below,bulkTick] {0};
					\draw[line width=.25pt] (-.76,0)--(-.87,0) node[left,bulkTick] {0};
					\draw[line width=.25pt] (1,-.76)--(1,-.87) node[below,bulkTick] {1};
					\draw[line width=.25pt] (-.76,1)--(-.87,1) node[left,bulkTick] {1};
					\draw[line width=.25pt] (2,-.76)--(2,-.87) node[below,bulkTick] {2};
					\draw[line width=.25pt] (-.76,2)--(-.87,2) node[left,bulkTick] {2};
					\draw[line width=.25pt] (3,-.76)--(3,-.87) node[below,bulkTick] {3};
					\draw[line width=.25pt] (-.76,3)--(-.87,3) node[left,bulkTick] {3};
					\draw[line width=.25pt] (4,-.76)--(4,-.87) node[below,bulkTick] {4};
					\draw[line width=.25pt] (-.76,4)--(-.87,4) node[left,bulkTick] {4};
					\node[font=\small] at (2.0,6.02) {Target $(i',j')$};
				\end{scope}
				\draw[bulkMapArrow] (5.7,2.0)--(6.85,2.0) node[midway,above,font=\small] {$\psi_5$};
				\node[font=\small] at (6.075,6.95) {$a=5\quad(a\equiv2\pmod3)$};
				\node[font=\small] at (2.5,-1.80)
				{\textsf{A}: $j'=\pi(j)$ for $j=0,1,2$};
				\begin{scope}[shift={(1.1,-2.65)}]
					\BulkCycle{BulkAStroke}{BulkA}{2}{1}
				\end{scope}
				\node[font=\small] at (9.7,-1.80)
				{\textsf{B}: $i'=\pi(i-1)$ for $i=1,2,3$};
				\begin{scope}[shift={(8.3,-2.65)}]
					\BulkCycle{BulkBStroke}{BulkB}{2}{1}
				\end{scope}
				\node[font=\small] at (6.075,-4.00)
				{\textsf{C1--C4}: see \eqref{eq:psi2c}.};
	\end{tikzpicture}}}
	\begin{figure}[h]
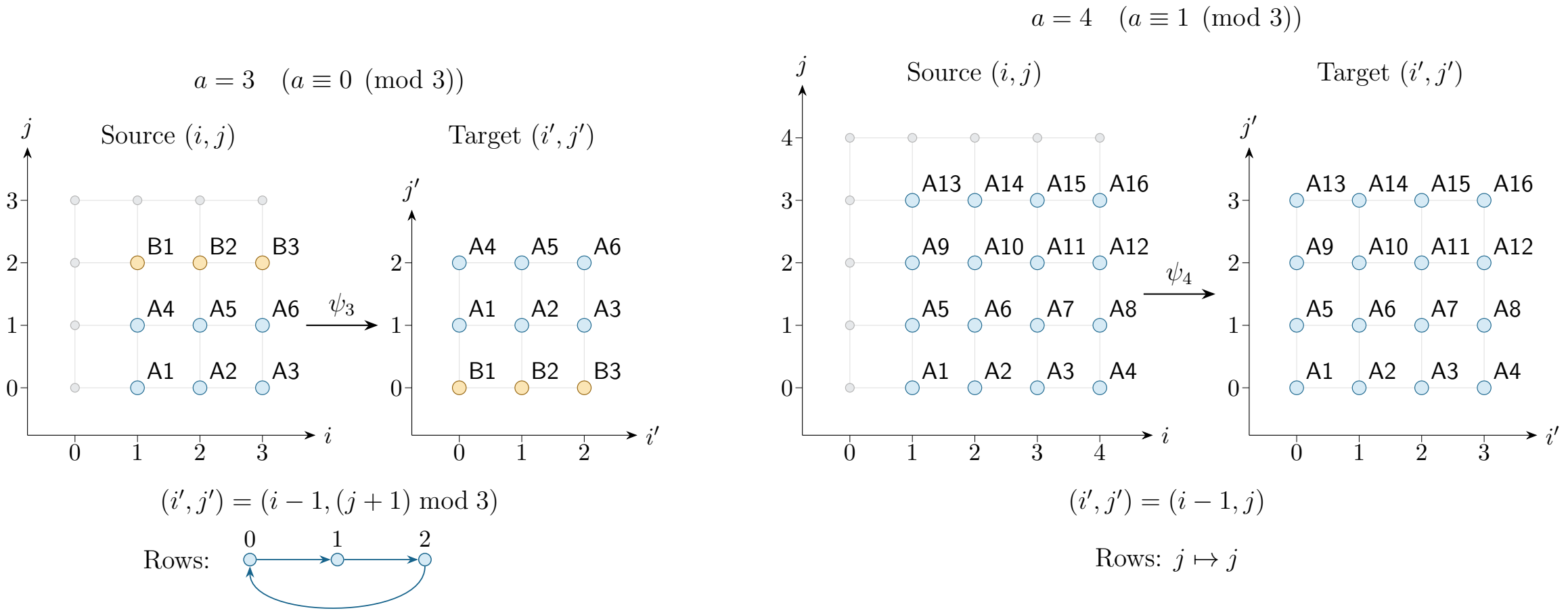

		\centering
		\BulkMapsOverview
		\caption{The maps $\psi_a$ for $a=3,4$.}
		\label{fig:three-maps}
	\end{figure}
	
\begin{figure}[htbp]
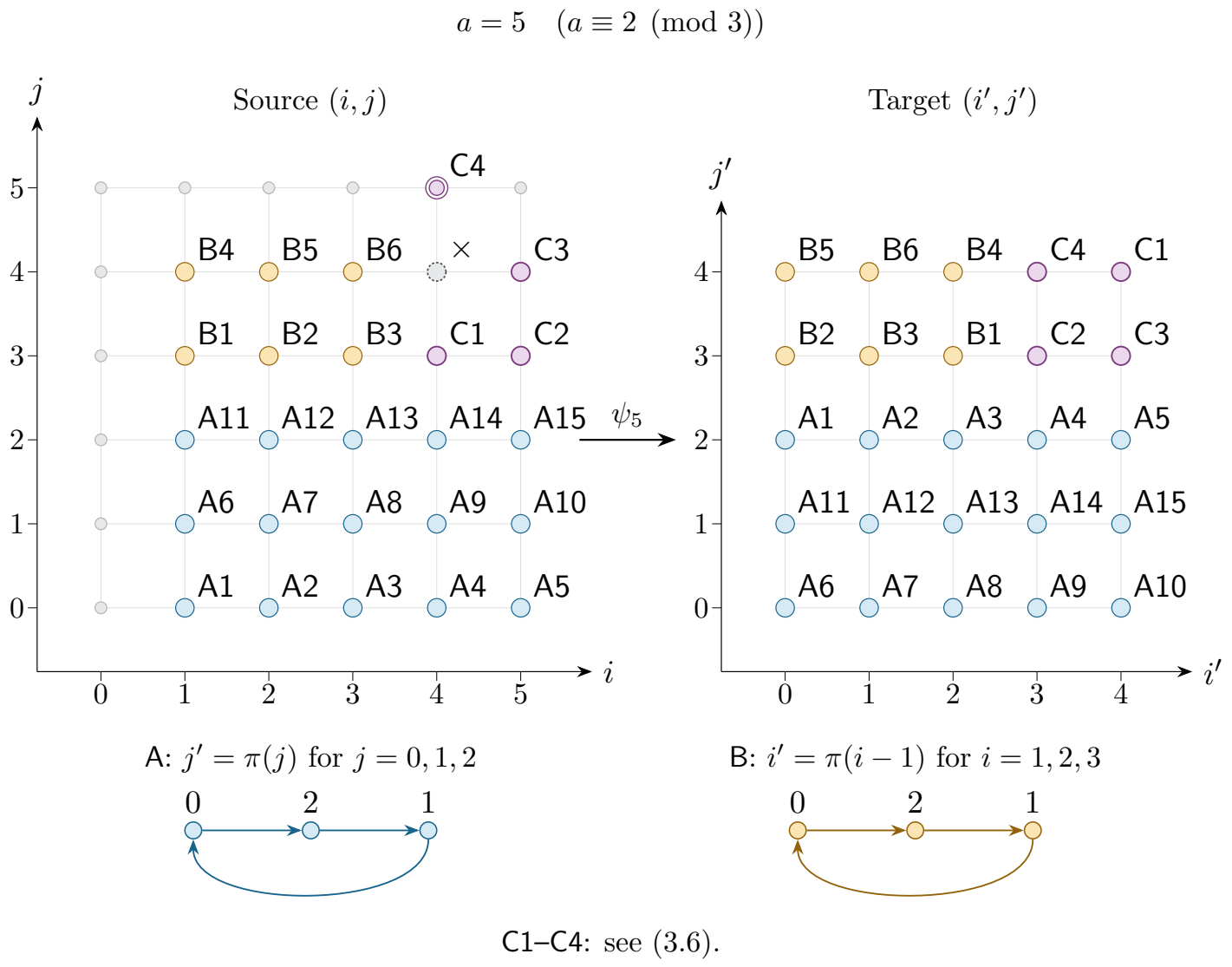

		\centering
		\BulkMapFiveDetail
		\caption{The map $\psi_5$, with $\pi=(0\ 2\ 1)$.}
		\label{fig:five-map}
	\end{figure}

	For $a\equiv2\pmod3$, let $\pi$ be the cycle $(0\ 2\ 1)$,
	so that $\pi(0)=2$, $\pi(1)=0$ and $\pi(2)=1$. Since $3\mid a-2$,
	we divide the bottom $a-2$ rows into consecutive groups of three.
	Within each group we permute the rows by $\pi$ and shift the columns
	one place to the left. Thus
	\begin{equation}\label{eq:psi2a}
		\psi_a(i,j)=
		\left(i-1,3\left\lfloor\frac j3\right\rfloor+\pi(j\bmod3)\right)
		\qquad(0\leq j<a-2).
	\end{equation}
	In the top two rows of the original $a\times a$ array
	$D_a^0$, namely $j=a-2,a-1$ in the translated coordinates, we leave
	the row index unchanged for $1\le i\le a-2$. After shifting these
	columns one place to the left, we permute them in groups of three
	by the same cycle $\pi$. Thus
	\begin{equation}\label{eq:psi2b}
		\psi_a(i,j)=
		\left(3\left\lfloor\frac{i-1}{3}\right\rfloor+
		\pi\bigl((i-1)\bmod3\bigr),j\right)
		\quad(j\in\{a-2,a-1\},\ 1\le i\le a-2).
	\end{equation}
	The four remaining points, including the point moved up in Step~1,
	are labeled C1--C4, as seen in Figure~\ref{fig:five-map}. We assign their
	images as follows.
	\begin{equation}\label{eq:psi2c}
		\begin{array}{c|c|c}
			\text{Labels}&(i,j)&\psi_a(i,j)\\\hline
			\textsf{C1}&(a-1,a-2)&(a-1,a-1)\\
			\textsf{C2}&(a,a-2)&(a-2,a-2)\\
			\textsf{C3}&(a,a-1)&(a-1,a-2)\\
			\textsf{C4}&(a-1,a)&(a-2,a-1)
		\end{array}.
	\end{equation}
	The images in \eqref{eq:psi2a}, \eqref{eq:psi2b} and
	\eqref{eq:psi2c} are, respectively,
	\[
	\begin{aligned}
		M_1&=\{0,1,\ldots,a-1\}\times\{0,1,\ldots,a-3\},\\
		M_2&=\{0,1,\ldots,a-3\}\times\{a-2,a-1\},\\
		M_3&=\{a-2,a-1\}^2.
	\end{aligned}
	\]
	These sets partition the target square $\{0,1,\ldots,a-1\}^{2}$. To recover the preimage
	of $(i',j')$, we apply $\pi^{-1}$ within the appropriate group of
	rows in $M_1$ or columns in $M_2$, then shift the point one unit
	to the right. In $M_3$ the preimages can be read off from
	\eqref{eq:psi2c}. Hence $\psi_a$ is a bijection.

	For example, take $k=2$ and $m=4$. Then $a=5$, $t=e_4=14$ and $e_3=9$.
	In Figure~\ref{fig:five-map}, the blue points in rows $0,1,2$
	go to rows $2,0,1$, respectively. In rows $3$ and $4$, the
	orange points in columns $1,2,3$ go to columns $2,0,1$.
	The four purple points follow \eqref{eq:psi2c}.
	Here C4 gives $\psi_5(4,5)=(3,4)$, so that
	\eqref{eq:local-map} yields $\phi(18,19)=(12,13)$.
	
	\FloatBarrier
	
	\noindent\textbf{Step 3. Verify the displacement.}
	Let $p=(t+i,t+j)$ with $(i,j)\in D_a$ and put
	$\Delta_i=i-i'$ and $\Delta_j=j-j'$. By \eqref{eq:local-map},
	$p-\phi(p)=(a+\Delta_i,a+\Delta_j)$. Thus \eqref{eq:displacement}
	requires
	\begin{equation*}
		3\alpha=a+2\Delta_i-\Delta_j,\qquad
		3\beta=a+2\Delta_j-\Delta_i.
	\end{equation*}
	For $a\equiv1\pmod3$, \eqref{eq:psi1} gives
	$(3\alpha,3\beta)=(a+2,a-1)$. For $a\equiv0\pmod3$,
	\eqref{eq:psi0} gives $(a+3,a-3)$ if $j<a-1$ and $(3,3a-3)$
	if $j=a-1$. In both cases the two entries are nonnegative multiples
	of $3$. For $a\equiv2\pmod3$, the differences
	$s-\pi(s)$ are $-2,1,1$ for $s=0,1,2$, respectively. Hence
	\eqref{eq:psi2a} gives $(\Delta_i,\Delta_j)=(1,-2)$ or $(1,1)$,
	and \eqref{eq:psi2b} gives $(-1,0)$ or $(2,0)$. Of the four points
	in \eqref{eq:psi2c}, only C1 gives a new difference, namely $(0,-1)$.
	We obtain
	\[
	\begin{array}{c|cc}
		(\Delta_i,\Delta_j)&3\alpha&3\beta\\ \hline
		(1,-2)&a+4&a-5\\
		(1,1)&a+1&a+1\\
		(-1,0)&a-2&a+1\\
		(2,0)&a+4&a-2\\
		(0,-1)&a+1&a-2
	\end{array}
	\]
	Since $a\equiv2\pmod3$ and $a\ge5$, each entry in the last two
	columns is again a nonnegative multiple of $3$.
	
	Finally, since $\psi_a$ is a bijection, \eqref{eq:local-map}
	gives
	\[
	\phi(D_a+(t,t))=(t-a,t-a)+\{0,1,\ldots,a-1\}^2=\Qcal_{m-1}\subset\Pcal.
	\]
	These image squares are pairwise disjoint for distinct even $m$.
	\FloatBarrier
	
	\section{Matching the remaining points}\label{subsec:remaining}
	
	We now complete the second stage of $\phi$ by matching the $2a+1$ remaining
	points of each negative square to the first two columns of the strip
	$\Tcal$.
	
	For even $m\ge2$, retain $t=e_m$ and $a=m+k-1$ from
	Section~\ref{sec:injection} and put $h=a+1=m+k$. In the translated
	coordinates, the remaining points form the set
	$\mathcal R_a=(\Qcal_m-(t,t))\setminus D_a$. For $a\equiv0,1\pmod3$,
	we have
	\begin{equation}\label{eq:remaining-points}
		\mathcal R_a=
		\{(0,j):0\le j\le a\}\sqcup\{(i,a):1\le i\le a\}.
	\end{equation}
	When $a\equiv2\pmod3$, we remove $(a-1,a)$ from this list and put
	$(a-1,a-1)$ in its place. The number of remaining points is
	$|{\mathcal R_a}|=2a+1=2h-1$ in either case.
	For $p=(t+i,t+j)$, the offset
	$V(p)-t=2j-i$ takes the values $0,2,\ldots,2h-2$ on the first group in
	\eqref{eq:remaining-points} and $h-1,\ldots,2h-3$ on the second. When
	$3\mid h$, the replacement removes one occurrence of $h$ and adds
	one of $h-2$.
	For $h\ge4$, put
	\[
	M_h^0=\{0,2,\ldots,2h-2\}\uplus\{h-1,h,\ldots,2h-3\},
	\]
	where $\uplus$ denotes multiset union. The multiset of offsets is
	\[
	M_h=
	\begin{cases}
		M_h^0,&3\nmid h,\\
		(M_h^0\setminus\{h\})\uplus\{h-2\},&3\mid h,
	\end{cases}
	\]
	where the difference removes one occurrence of $h$.
	
	\begin{lem}\label{lem:ordered}
		For every $h\ge4$, there is an injection that sends each occurrence
		$v$ in $M_h$ to an integer $w$ satisfying
		\[
		-2\le w\le2h-2,\qquad w\le v,\qquad w\equiv v\pmod3.
		\]
	\end{lem}
	
	\begin{proof}
		For $c\in\{0,1,2\}$ and $\lambda\in\Z$, let
		\begin{align*}
			L_c(\lambda)&=\#\{v\in M_h:v\le \lambda,\ v\equiv c\pmod3\},\\
			T_c(\lambda)&=\#\{w\in[-2,2h-2]\cap\Z:w\le \lambda,\ w\equiv c\pmod3\},
		\end{align*}
		where the count $L_c(\lambda)$ includes multiplicities.
		In each class, we sort the occurrences in $M_h$ and the integers
		in the target interval by value, then match the two lists in order.
		For this to work it suffices to show
		\begin{equation}\label{eq:prefix}
			L_c(\lambda)\le T_c(\lambda)\qquad(c=0,1,2,\ \lambda\in\Z).
		\end{equation}
		
		Indeed, taking $\lambda$ to be the value of the $i$th source
		occurrence gives at least $i$ targets at or below that value.
		So the $i$th target exists and is at most the $i$th source value.
		
		Let $L_c^0(\lambda)$ denote the corresponding count for $M_h^0$.
		For $\lambda<h-2$, each source counted by $L_c^0(\lambda)$ is a distinct
		even integer already in the target interval. If $h-2\le \lambda\le2h-3$,
		we cancel one copy of each integer in $[h-1,\lambda]\cap\Z$ from
		both counts. At $\lambda=h-2$ there is nothing to cancel. This leaves
		the target interval $[-2,h-2]\cap\Z$ and a subset of
		\[
		\{2j:0\le j\le h-2\}.
		\]
		Table~\ref{tab:residues} compares the residue counts of this
		full even set with those of the remaining target interval.
		The last column gives the excess of the target counts over the
		corresponding counts of even integers.
		\begin{table}[ht]
			\centering
			\caption{Residue counts in the order $(0,1,2)$ modulo $3$.}
			\label{tab:residues}
			\begin{tabular}{cccc}
				\toprule
				$h$&$\{2j:0\le j\le h-2\}$&$[-2,h-2]\cap\Z$&Difference\\
				\midrule
				$3\ell$&$(\ell,\ell-1,\ell)$&$(\ell,\ell+1,\ell)$&$(0,2,0)$\\
				$3\ell+1$&$(\ell,\ell,\ell)$&$(\ell,\ell+1,\ell+1)$&$(0,1,1)$\\
				$3\ell+2$&$(\ell+1,\ell,\ell)$&$(\ell+1,\ell+1,\ell+1)$&$(0,1,1)$\\
				\bottomrule
			\end{tabular}
		\end{table}
		
		Every difference in the table is nonnegative.
		At $\lambda=2h-2$, both multisets acquire one copy of $2h-2$
		in the same residue class, and neither count changes as $\lambda$
		increases further. Therefore
		$L_c^0({\lambda})\le T_c({\lambda})$ for every ${\lambda}$.
		
		If $3\nmid h$, then $M_h=M_h^0$ and \eqref{eq:prefix} follows.
		If $3\mid h$, the first row of Table~\ref{tab:residues} bounds
		$\bigl(T_c({\lambda})-L_c^0({\lambda})\bigr)_{c=0}^{2}$ componentwise from below
		by $(0,2,0)$ for $h-2\le {\lambda}\le 2h-3$. The bound extends to
		$\lambda\ge 2h-2$, since the difference in each residue
		class remains unchanged.
		
		Write $h=3\ell$. Replacing one occurrence of $3\ell$ by $3\ell-2$
		leaves the counts unchanged for ${\lambda}<3\ell-2$. The addition raises
		the class-$1$ source count by one for ${\lambda}\ge 3\ell-2$, and the deletion
		lowers the class-$0$ source count by one for ${\lambda}\ge 3\ell$. Hence,
		\[
		\bigl(T_c({\lambda})-L_c({\lambda})\bigr)_{c=0}^{2}
		\ge
		\begin{cases}
			(\ell,\ell+1,\ell)-(\ell,\ell,\ell)=(0,1,0),
			& 3\ell-2\le {\lambda}<3\ell,\\
			(\ell,\ell+1,\ell)-(\ell-1,\ell,\ell)=(1,1,0),
			& {\lambda}\ge 3\ell.
		\end{cases}
		\]
		This proves \eqref{eq:prefix}, and the ordered matching proves the lemma.
	\end{proof}
	
	When two lattice points give the same offset, we order their
	coordinate pairs lexicographically. This fixes which point receives
	each target. For instance, for \(h=4\), the remaining points
	\(p=(t+i,t+j)\) have local coordinates \((i,j)\) in the set
	\[
	P=\{(0,j):0\le j\le3\}\cup\{(i,3):1\le i\le3\},
	\qquad V(p)-t=v(i,j)=2j-i.
	\]
	The offsets form the multiset
	\[
	M_4=\{\!\{0,2,3,4,4,5,6\}\!\},
	\]
	and the target integers lie in \([-2,6]\cap\mathbb Z\).
	The two points with offset $4$ satisfy
	$(0,2)<_{\mathrm{lex}}(2,3)$. The matching is therefore
	\[
	\begin{array}{c|c|c}
		\text{Residue}&\text{ Ordered points}&\text{ Assigned integers}\\ \hline
		0&(0,0),\ (3,3),\ (0,3)&0,\ 3,\ 6\\
		1&(0,2),\ (2,3)&-2,\ 1\\
		2&(0,1),\ (1,3)&-1,\ 2
	\end{array}
	\]
	In particular, the tie rule assigns \(-2\) to \((0,2)\) and
	\(1\) to \((2,3)\).
	
	For each remaining point $p$, Lemma~\ref{lem:ordered} matches
	the offset $V(p)-t$ to an integer $w\in[-2,2h-2]$. We have
	\[
	w\le V(p)-t,\qquad w\equiv V(p)-t\pmod3.
	\]
	Adding $t$ puts the assigned values $W=t+w$ in the interval
	\begin{equation*}
		I_m=[e_m-2,e_m+2(m+k)-2]\cap\Z.
	\end{equation*}
	For even $m\ge2$, direct calculation gives
	\begin{equation*}
		e_{m+2}-e_m=2(m+k)+1,\qquad
		\min I_{m+2}=\max I_m+1.
	\end{equation*}
	Since $\min I_2=2k-1$, the intervals for even $m\ge2$ are disjoint
	and cover $[2k-1,\infty)\cap\Z$.
	
	\begin{proof}[Proof of Theorem~\ref{thm:main}]
		For $W\ge2k-1$, define
		\begin{equation*}
			b(W)=
			\begin{cases}
				(0,W/2),&W\text{ even},\\
				(1,(W+1)/2),&W\text{ odd}.
			\end{cases}
		\end{equation*}
		The first coordinate of $b(W)$ is $0$ or $1$, both below $k$,
		and $W\ge2k-1$ makes its second coordinate at least $k$.
		For a remaining point $p$ matched to $w$, set $W=t+w$ and $\phi(p)=b(W)$. Then
		\[
		V(\phi(p))=W\le V(p),\qquad V(\phi(p))\equiv V(p)\pmod3.
		\]
		For the other coordinate, $0\le i,j\le a$ and the definition
		of $b(W)$ give
		\[
		U(p)=t+2i-j\ge t-a=e_{m-1}\ge k,
		\qquad U(\phi(p))\le2-k\le0.
		\]
		This gives \eqref{eq:matching-order} and hence \eqref{eq:displacement}.
		For each even $m\ge2$, the corresponding points in the strip lie in
		\[
		\Tcal_m:=b(I_m)
		=\{(u,v)\in\Tcal:u\in\{0,1\},\ V(u,v)\in I_m\}.
		\]
		The remaining points of $\Qcal_m$ map into $\Tcal_m$ and have
		distinct images there, since the ordered matching assigns distinct
		values of $W$ and $V(b(W))=W$. The sets $\Tcal_m$ are pairwise
		disjoint because the intervals $I_m$ are pairwise disjoint.
		Since $\Tcal$ is disjoint from every positive square,
		this completes the construction of the injection
		$\phi:\Ncal\to\Pcal$ satisfying \eqref{eq:displacement}.
		It now follows from \eqref{eq:signed-points} and
		\eqref{eq:paired-positive} that $F_k(x,y)\succeq0$.
	\end{proof}
	
	\section{Proof of Theorem~\ref{thm:Zhou}}\label{sec:applications}
	
	We write $J_k^{(\infty)}(z,q)=J_k(z,q)$. For $k\ge1$,
	$d\in\Z_{\ge2}\cup\{\infty\}$ and $n,s\in\Z$, let
	\[
	c_{k,d}(n,s)=[q^{T_k+n}z^s]J_k^{(d)}(z,q),
	\qquad c_k(n,s)=c_{k,2}(n,s).
	\]
	We shall prove that
	\begin{equation}\label{eq:all-support}
		c_{k,d}(n,s)
		\begin{cases}
			=1,&n\ge0,\quad |s|=n+k,\\
			\ge1,&n\ge0,\quad |s|<n+k,\\
			=0,&\text{otherwise}.
		\end{cases}
	\end{equation}
	
	Since $c_{k,d}(n,s)=0$ for $n<0$, we may assume that $n\ge0$.
	Consider the term with $j=k+r$, $r\ge0$, in the numerator of
	$J_k^{(d)}(z,q)$. Its $q$-degree is $T_k+r(2k+r+1)/2$, and the
	powers of $z$ in $\chi_{k+r}(z)$ range from $-k-r$ to $k+r$.
	Every monomial $q^uz^v$ in $(zq,q/z;q)_d^{-1}$ satisfies $|v|\le u$.
	Thus a contribution from this term requires
	\[
	|s|\le k+r+n-\frac{r(2k+r+1)}2
	=n+k-\frac{r(2k+r-1)}2\le n+k.
	\]
	If $|s|=n+k$, then $r=0$ and $|v|=u=n$. Thus the only contributions
	at $s=n+k$ and $s=-n-k$ are
	$q^{T_k}z^k(zq)^n$ and $q^{T_k}z^{-k}(q/z)^n$, respectively. Hence
	\begin{equation}\label{eq:finite-endpoints}
		c_{k,d}(n,n+k)=c_{k,d}(n,-n-k)=1\qquad(n\ge0).
	\end{equation}
	The factor $(zq^3,q^3/z;q)_{d-2}^{-1}$ in \eqref{eq:Jd-J2} has nonnegative coefficients and constant term $1$,
	so $c_{k,d}(n,s)\ge c_k(n,s)$ once $J_k^{(2)}(z,q)\succeq0$.
	It remains to prove $c_k(n,s)>0$ for $n\ge0$ and $|s|\le n+k$.
	
	\subsection{The case \texorpdfstring{$k\ge2$}{k \unichar{8805} 2}}\label{subsec:large-k}\leavevmode
	We use the specialization $(x,y)=(z,q/z)$ in Theorem~\ref{thm:main}.
	Canceling $1-x$ in \eqref{eq:F} gives
	\[
	F_k(x,y)=\frac{\displaystyle\sum_{j\ge0}(-1)^j
		x^{e_j}y^{f_j}[2j+2k+1]_x}{(1-y)(1-x^2y)(1-xy^2)}.
	\]
	Since $f_j=T_{k+j}-T_k$ and
	$e_j-f_j=-j$, we obtain, for every $k\ge1$,
	\begin{equation}\label{eq:J2-F}
		(1-zq^2)J_k^{(2)}(z,q)=q^{T_k}z^{-k}F_k(z,q/z).
	\end{equation}
	Consequently, Theorem~\ref{thm:main} is equivalent to
	$(1-zq^2)J_k^{(2)}(z,q)\succeq0$ for $k\ge2$.
	
	By \eqref{eq:Jd-J2}, we also have
	$(1-zq^2)J_k^{(d)}(z,q)\succeq0$. Using the symmetry under $z\mapsto z^{-1}$,
	we obtain
	\begin{equation}\label{eq:refinement}
		c_{k,d}(n,s)\ge
		\max\{c_{k,d}(n-2,s-1),c_{k,d}(n-2,s+1)\}.
	\end{equation}
	For $r\in\Nzero$ and $t\in\Z$ with $|t|\le r$ and $t\equiv r\pmod2$,
	iterating \eqref{eq:refinement} therefore gives
	\[
	c_{k,d}(n,s)\ge c_{k,d}(n-2r,s+t).
	\]
	
	We now prove strict positivity for $d=2$ by induction on $n$.
	For $n=0,1$, $c_k(n,s)>0$ for $|s|\le n+k$, since
	\[
	[q^{T_k}]J_k^{(2)}(z,q)=\chi_k(z),\qquad
	[q^{T_k+1}]J_k^{(2)}(z,q)=(z+z^{-1})\chi_k(z).
	\]
	For $n\ge2$, symmetry and \eqref{eq:finite-endpoints} allow us
	to assume that $0\le s<n+k$. Then $|s-1|\le n+k-2$, so
	\eqref{eq:refinement} and the induction hypothesis give
	$c_k(n,s)\ge c_k(n-2,s-1)>0$.
	
	\subsection{The case \texorpdfstring{$k=1$}{k = 1}}\label{subsec:one}\leavevmode
	The relation \eqref{eq:refinement} fails for $k=1$ and $d=2$,
	since \eqref{eq:J2-F} gives
	\[
	[q^5z^0](1-zq^2)J_1^{(2)}(z,q)=[x^5y^4]F_1(x,y)=-1.
	\]
	As $T_1=1$, it suffices to prove
	\[
	J_1^{(2)}(z,q)\succeq\sum_{n\ge1}q^n\chi_n(z).
	\]
	To this end, we pair the terms with indices $2r+1$ and $2r+2$
	in the numerator of $J_1^{(2)}(z,q)$.
	Let $a=zq$, $b=q/z$, $c=zq^2$, $e=q^2/z$ and
	$D=(1-a)(1-b)(1-c)(1-e)$. Put
	\[
	B_0(z)=0,\qquad B_j(z)=\sum_{i=0}^{j-1}z^{2i-j+1}\quad(j\ge1).
	\]
	Then $\chi_j(z)=B_j(z)+B_{j+1}(z)$. For $j\ge1$, define
	\[
	R_j(z,q)=\frac{\chi_j(z)-B_{j-1}(z)-q^{j+1}\chi_{j+1}(z)
		+q^{2j+3}B_{j+1}(z)}{D}.
	\]
	Since $T_{j+1}-T_j=j+1$ and $T_{j+2}-T_j=2j+3$, we have
	\[
	\frac{q^{T_j}\chi_j(z)-q^{T_{j+1}}\chi_{j+1}(z)}{D}
	=q^{T_j}R_j(z,q)
	+\frac{q^{T_j}B_{j-1}(z)-q^{T_{j+2}}B_{j+1}(z)}{D}.
	\]
	When we sum over odd $j= 2r+1  \ge1$, the terms involving $B_{2r}(z)$
	cancel in pairs for $r\ge1$. Since $B_0(z)=0$ and
	$T_{2r+1}=2r^2+3r+1$, we obtain
	\begin{equation}\label{eq:odd-tail}
		q^{-1}J_1^{(2)}(z,q)
		=\sum_{r\ge0}q^{2r^2+3r}R_{2r+1}(z,q).
	\end{equation}
	To control the series in \eqref{eq:odd-tail}, we first
	compare consecutive odd-indexed $R_j$ and then establish a
	lower bound for $R_1$.
	
	\begin{lem}\label{lem:odd-step}
		For every odd integer $j\ge1$, we have
		\[
		R_{j+2}(z,q)\succeq q^2R_j(z,q).
		\]
	\end{lem}
	
	\begin{proof}
		Fix an odd integer $j\ge1$
		and put $t=q^{j+1}$ and $E_i=z^i+z^{-i}$. For brevity, we omit
		the arguments of $B_i$ and $R_i$. Since
		$\chi_j-B_{j-1}=B_j+E_j$ and $B_{j+2}=B_j+E_{j+1}$, subtraction gives
		\[
		\begin{aligned}
			D(R_{j+2}-q^2R_j)
			={}&(1-q^2)(B_j-q^3t^2B_{j+1})
			+E_{j+1}+E_{j+2}-q^2E_j\\
			&-q^2t(E_{j+2}+E_{j+3})+q^5t^2E_{j+2}.
		\end{aligned}
		\]
		Write $\operatorname{Sym} f(z,q)=f(z,q)+f(z^{-1},q)$. For a monomial
		$M$ and an indeterminate $w$, put
		\begin{align*}
			& K(M)=\frac{(1-q^2)(1-M)}{D},\\
			& H(w)=2(z+z^2-q^2)-2q^2wz^2(1+z)+q^3w^2(2q^2z^2+q^2-1).
		\end{align*}
		Noting that  $2B_{j+1}=E_1B_j+E_j$, we can now write
		\begin{equation}\label{eq:odd-difference}
			2(R_{j+2}-q^2R_j)
			=\operatorname{Sym}\left(B_j K(zq^3t^2)+z^j\frac{H(t)}{D}\right).
		\end{equation}
		Since $B_j$ has nonnegative coefficients, it suffices to show that
		$K(zq^3t^2)\succeq0$ and $H(t)/D\succeq0$.
		We use the same cancellation as in \eqref{eq:paired-positive}.
		For monomials $u_1,\ldots,u_\ell$ of positive $q$-degree and
		$m_1,\ldots,m_\ell\in\Nzero$, expanding the geometric series gives
		\[
		\frac{1-u_1^{m_1}\cdots u_\ell^{m_\ell}}
		{(1-u_1)\cdots(1-u_\ell)}
		=\sum_{\substack{n_1,\ldots,n_\ell\ge0\\
				n_i<m_i\ \text{for some }i}}
		u_1^{n_1}\cdots u_\ell^{n_\ell}\succeq0.
		\]
		Since $q^2=ab$ and $t^2=(ce)^{(j+1)/2}$, the preceding
		identity gives
		\[
		K(t^2)=\frac{1-ab}{(1-a)(1-b)}
		\frac{1-(ce)^{(j+1)/2}}{(1-c)(1-e)}\succeq0.
		\]
		To handle the other values of $M$, note that
		\[
		K(M)=\frac{a(1-M/a)}{(1-a)(1-c)(1-e)}
		+\frac{1-bM}{(1-b)(1-c)(1-e)}.
		\]
		For $M=q^3$ we have $M/a=e$ and $bM=b^2c$, so $K(q^3)\succeq0$.
		For $M=zq^r$ with $r\ge5$ odd, we have $M/a=q^{r-1}$ and
		$bM=q^{r+1}$. Every even integer at least $4$ is a nonnegative
		integer combination of $4$ and $6$. Since $ce=q^4$ and
		$(ae)^2=(bc)^2=q^6$, the same observation gives
		$K(zq^r)\succeq0$ and, by symmetry, $K(q^r/z)\succeq0$.
		
		We now compare $H(t)$ with $H(1)$. Since $q^3t=q^{j+4}$ and
		$(1-t)/(1-q^2)=[(j+1)/2]_{q^2}$, we have
		\[
		\frac{H(t)-H(1)}{D}
		=2q^2\frac{1-t}{1-q^2}
		\left(z^2K(q^3)+z^3K(q^3t/z)\right)+q^3K(t^2)\succeq0.
		\]
		For $H(1)$, direct expansion gives
		\[
		\begin{aligned}
			H(1)={}&z(1-e)(2-a-bc)+z^2(1-c)(2-a-ab)\\
			&+qz^3(1-b)(1-ae)+qz^2(1-b^2)(1-a^2).
		\end{aligned}
		\]
		Writing $2-a-bc=(1-a)+(1-bc)$ and $2-a-ab=(1-a)+(1-ab)$,
		we see that each term divided by $D$ has nonnegative coefficients.
		Thus $H(t)/D\succeq0$. Since $K(zq^3t^2)=K(zq^{2j+5})\succeq0$,
		the desired inequality follows from \eqref{eq:odd-difference}.
	\end{proof}
	
	\begin{proof}[Proof of Theorem~\ref{thm:Zhou}]
		
		Returning to \eqref{eq:odd-tail}, we apply
		Lemma~\ref{lem:odd-step} successively to obtain
		\[
		R_{2r+1}(z,q)\succeq q^{2r}R_1(z,q)\qquad(r\ge0).
		\]
		For $j=1$, we have 
		\[
		R_1(z,q)=
		\frac{\chi_1(z)-q}{(1-a)(1-b)}
		+\frac{q+q^2+q^3}{(1-c)(1-e)}
		+\frac{e}{(1-b)(1-e)}
		+\frac{c}{(1-a)(1-c)}.
		\]
		The last
		three fractions have nonnegative coefficients. For the first one,
		summing the powers of $z$ in $\chi_{n+1}(z)$ gives
		\[
		\sum_{n\ge0}q^n\chi_{n+1}(z)
		=\frac{1}{1-q}\left(1+\frac{z}{1-zq}
		+\frac{z^{-1}}{1-q/z}\right)
		=\frac{\chi_1(z)-q}{(1-a)(1-b)}.
		\]
		Hence $R_1(z,q)\succeq0$, and \eqref{eq:odd-tail} yields
		\[
		q^{-1}J_1^{(2)}(z,q)
		\succeq\sum_{r\ge0}q^{2r^2+5r}R_1(z,q)
		\succeq R_1(z,q)
		\succeq\sum_{n\ge0}q^n\chi_{n+1}(z).
		\]
		Since $\chi_{n+1}(z)=\sum_{s=-n-1}^{n+1}z^s$,
		we have $c_1(n,s)\ge1$ for $n\ge0$ and $|s|\le n+1$.
		Combining the two cases with \eqref{eq:finite-endpoints} and
		\eqref{eq:Jd-J2} proves \eqref{eq:all-support}. Taking $d=2$ gives
		Theorem~\ref{thm:Zhou}.
	\end{proof}
	
	\section{Partition inequalities}\label{sec:partitions}
	
	We conclude with two partition inequalities obtained from
	Theorem~\ref{thm:main} and \eqref{eq:all-support}, respectively.
	The first concerns partitions with four types of parts, and the second
	concerns ordered pairs of partitions with a prescribed difference in length.
	
	For $R>S\ge1$ and $N\in\Nzero$, let
	\begin{equation*}
		\rho_{R,S}(N)=
		\#\left\{(a,b,c,d)\in\Nzero^4:
		Sa+(R-S)b+(R+S)c+(2R-S)d=N\right\}.
	\end{equation*}
	Thus $\rho_{R,S}$ counts partitions with four types of parts of
	sizes $S,R-S,R+S,2R-S$. The four types are distinguishable even when their sizes coincide. We set $\rho_{R,S}(N)=0$ for $N<0$.
	It is direct to see that 
	\[
	\sum_{N\ge0}\rho_{R,S}(N)q^N
	=\frac1{(q^S,q^{R-S};q^R)_2}.
	\]
	
	Specializing the two variables
	in Theorem~\ref{thm:main} gives the following inequality.
	
	\begin{cor}\label{cor:restricted-partitions}
		For all integers $R>S\ge1$, $k\ge2$, and $N\ge0$,
		\begin{equation*}
			\sum_{j\ge k}(-1)^{j-k}
			\left(
			\rho_{R,S}(N-RT_j+Sj)
			-\rho_{R,S}(N-RT_j-S(j+1))
			\right)\ge0.
		\end{equation*}
	\end{cor}
	
	\begin{proof}
		Take $(x,y)=(q^S,q^{R-S})$ in \eqref{eq:F}. Since
		\[
		RT_k-Sk+Se_i+(R-S)f_i=RT_{k+i}-S(k+i),
		\]
		the sum on the left is the coefficient of $q^N$ in
		$q^{RT_k-Sk}F_k(q^S,q^{R-S})$ with $j=k+i$.
		Thus it is nonnegative by Theorem~\ref{thm:main}.
	\end{proof}
	
	For a partition $\lambda$, let $|\lambda|$ be the sum of its parts
	and $\ell(\lambda)$ the number of parts. Both are zero for the empty
	partition. For $d\in\Z_{\ge2}\cup\{\infty\}$, let $p_d(N,s)$ count
	ordered pairs of partitions $(\lambda,\mu)$ with
	\[
	|\lambda|+|\mu|=N,\qquad \ell(\lambda)-\ell(\mu)=s,
	\]
	and with each part at most $d$ when $d$ is finite. We set $p_d(N,s)=0$
	for $N<0$. It has the following generating function 
	\begin{equation*}
		\sum_{N\ge0}\sum_{s\in\Z}p_d(N,s)q^Nz^s
		=\frac1{(zq,q/z;q)_d}.
	\end{equation*}
	
	\begin{cor}\label{cor:partition-pairs}
		Let $N\in\Nzero$ and $s\in\Z$. For $k\ge1$ and
		$d\in\Z_{\ge2}\cup\{\infty\}$, write
		\begin{equation}\label{eq:pair-inequality}
			A_{k,d}(N,s)=\sum_{j\ge k}(-1)^{j-k}
			\sum_{r=-j}^j p_d(N-T_j,s-r).
		\end{equation}
		Then
		\[
		A_{k,d}(N,s)
		\begin{cases}
			\ge1,&N\ge T_k,\quad |s|\le N-T_k+k,\\
			=0,&\text{otherwise}.
		\end{cases}
		\]
		Moreover, $A_{k,d}(N,\pm(N-T_k+k))=1$ for $N\ge T_k$.
	\end{cor}
	
	\begin{proof}
		By the generating function for $p_d(N,s)$ and
		\eqref{eq:pair-inequality}, we have
		\[
		A_{k,d}(N,s)=[q^Nz^s]J_k^{(d)}(z,q)
		=c_{k,d}(N-T_k,s).
		\]
		The assertion follows from \eqref{eq:all-support}.
	\end{proof}
	
	\par\medskip\noindent\textbf{Declaration of generative AI use.}\enspace During the preparation and revision of this manuscript, ChatGPT
	(OpenAI) was used to assist with language editing, organization,
	\LaTeX{} formatting, and the checking and refinement of mathematical
	arguments. The authors take full responsibility for the mathematical
	results, references, and final content of the manuscript.
	
	\par\medskip\noindent\textbf{Acknowledgements.}\enspace This work was supported by the National Natural Science Foundation of China (Grant Nos.~12571351 and 12071235), the Tianjin Natural Science Foundation (Grant No.~24JCZDJC01390), and the Fundamental Research Funds for the Central Universities of China (No. 63261129, 63261210).


\begin{thebibliography}{99}
		\setlength{\itemsep}{3.5pt plus .5pt minus .5pt}
		\setlength{\parsep}{0pt}
		
		\bibitem{Andrews1998}
		G.~E. Andrews,
		The Theory of Partitions,
		Cambridge Mathematical Library,
		Cambridge University Press, Cambridge, 1998.
		
		\bibitem{AndrewsMerca2012}
		G.~E. Andrews and M. Merca,
		The truncated pentagonal number theorem,
		J. Combin. Theory Ser. A \textbf{119} (2012), 1639--1643.
		
		\bibitem{AndrewsMerca2018}
		G.~E. Andrews and M. Merca,
		Truncated theta series and a problem of Guo and Zeng,
		J. Combin. Theory Ser. A \textbf{154} (2018), 610--619.
		
		\bibitem{BallantineFeigon2025}
		C. Ballantine and B. Feigon,
		Truncated theta series related to the Jacobi Triple Product identity,
		Discrete Math. \textbf{348} (2025), 114319.
		
		\bibitem{Chapman2003}
		R. Chapman,
		Partition identities arising from involutions,
		Australas. J. Combin. \textbf{27} (2003), 285--291.
		
		\bibitem{ChernWang2025}
		S. Chern and C. Wang,
		Truncated Jacobi triple product series II: Li, Lin, and Wang's
		nonnegativity conjecture,
		Proc. Roy. Soc. Edinburgh Sect. A (2025), 1--15,
		published online.
		
		\bibitem{DingSun2024}
		X. Ding and L.~H. Sun,
		{Analytic coefficient estimates for the stronger truncated Jacobi triple product series,
			\href{https://arxiv.org/abs/2411.13818v4}{arXiv:2411.13818v4}.}
		
		\bibitem{DingSun2025}
		X. Ding and L.~H. Sun,
		Truncated theta series from the Bailey lattice,
		Adv. in Appl. Math. \textbf{167} (2025), 102884.
		
		\bibitem{DingSun2026}
		X.~Ding and L.~H.~Sun,
		A combinatorial proof for the positivity of the normalized Jacobi triple product tails,
		J. Combin. Theory Ser. A \textbf{226} (2027), 106281.
		
		\bibitem{GasperRahman2004}
		G. Gasper and M. Rahman,
		Basic Hypergeometric Series,
		second ed., Encyclopedia of Mathematics and its Applications,
		vol.~96, Cambridge University Press, Cambridge, 2004.
		
		\bibitem{GuoZeng2013}
		V.~J.~W. Guo and J. Zeng,
		Two truncated identities of Gauss,
		J. Combin. Theory Ser. A \textbf{120} (2013), 700--707.
		
		\bibitem{HeJiZang2016}
		T.~Y. He, K.~Q. Ji, and W.~J.~T. Zang,
		Bilateral truncated Jacobi's identity,
		European J. Combin. \textbf{51} (2016), 255--267.
		
		\bibitem{Liu2025}
		J.-C. Liu,
		A general positivity result on coefficients of certain $q$-series,
		J. Algebraic Combin. \textbf{62} (2025), Article 46.
		
		\bibitem{LiuLiao2025}
		J.-C. Liu and K.-L. Liao,
		On the positive coefficients of two families of $q$-series,
		Exp. Math. (2025), published online.
		
		\bibitem{Mao2015}
		R. Mao,
		Proofs of two conjectures on truncated series,
		J. Combin. Theory Ser. A \textbf{130} (2015), 15--25.
		
		\bibitem{Mao2025}
		R. Mao,
		Asymptotics for the coefficients of the truncated theta series,
		Appl. Math. Comput. \textbf{507} (2025), 129592.
		
		\bibitem{Merca2021}
		M. Merca,
		Truncated theta series and Rogers--Ramanujan functions,
		Exp. Math. \textbf{30} (2021), 364--371.
		
		\bibitem{Merca2022}
		M. Merca,
		On two truncated quintuple series theorems,
		Exp. Math. \textbf{31} (2022), 606--610.
		
		\bibitem{SchlosserZhou2024}
		M.~J. Schlosser and N.~H. Zhou,
		Expansions of averaged truncations of basic hypergeometric series,
		Proc. Amer. Math. Soc. \textbf{152} (2024), 4659--4673.
		
		\bibitem{Shanks1951}
		D. Shanks,
		A short proof of an identity of Euler,
		Proc. Amer. Math. Soc. \textbf{2} (1951), 747--749.
		
		\bibitem{WangYee2019}
		C. Wang and A.~J. Yee,
		Truncated Jacobi triple product series,
		J. Combin. Theory Ser. A \textbf{166} (2019), 382--392.
		
		\bibitem{Warnaar2002}
		S.~O. Warnaar,
		Partial-sum analogues of the Rogers--Ramanujan identities,
		J. Combin. Theory Ser. A \textbf{99} (2002), 143--161.
		
		\bibitem{Wu2026}
		H. Wu,
		Positivity of Jacobi theta tails with finite denominators,
		preprint, November 2, 2026.
		
		\bibitem{Xia2026}
		E.~X.~W. Xia,
		New truncated sums on the Jacobi triple product identity and the
		quintuple product identity,
		J. Number Theory \textbf{281} (2026), 562--587.
		
		\bibitem{XiaYeeZhao2022}
		E.~X.~W. Xia, A.~J. Yee, and X. Zhao,
		New truncated theorems for three classical theta function identities,
		European J. Combin. \textbf{101} (2022), 103470.
		
		\bibitem{Yee2015}
		A.~J. Yee,
		A truncated Jacobi triple product theorem,
		J. Combin. Theory Ser. A \textbf{130} (2015), 1--14.
		
		\bibitem{Zhou2024}
		N.~H. Zhou,
		Positivity and tails of pentagonal number series,
		J. Combin. Theory Ser. A \textbf{208} (2024), 105933.
		
		\bibitem{Zhou2026}
		N.~H. Zhou,
		Positivity and tails of Jacobi theta series,
		\href{https://arxiv.org/abs/2607.10968}{arXiv:2607.10968} (2026).
		
	\end{thebibliography}
\end{document}